\documentclass[11pt,oneside,reqno]{amsart}

\usepackage{enumerate}
\swapnumbers
\newtheorem{Theorem}[subsection]{Theorem}
\newtheorem{Lemma}[subsection]{Lemma}
\newtheorem{Proposition}[subsection]{Proposition}
\newtheorem{Corollary}[subsection]{Corollary}
\theoremstyle{definition}
\newtheorem{Definition}[subsection]{Definition}
\newtheorem{Example}[subsection]{Example}
\theoremstyle{remark}
\newtheorem{Remark}[subsection]{Remark}

\usepackage{amssymb}
\usepackage{eucal}

\usepackage{geometry}
\usepackage[colorlinks=true,allcolors=blue]{hyperref}

\usepackage{tikz-cd}

\newcommand{\al}{\alpha}
\newcommand{\be}{\beta}
\newcommand{\ga}{\gamma}
\newcommand{\De}{\Delta}
\newcommand{\ep}{\varepsilon}
\newcommand{\la}{\lambda}
\newcommand{\om}{\omega}
\newcommand{\Om}{\Omega}

\newcommand{\Z}{\mathbb{Z}}
\newcommand{\C}{\mathbb{C}}
\newcommand{\F}{\mathbb{F}}

\newcommand{\Fgl}{\mathfrak{gl}}
\newcommand{\Fsl}{\mathfrak{sl}}
\newcommand{\Fosp}{\mathfrak{osp}}
\newcommand{\Fg}{\mathfrak{g}}
\newcommand{\FG}{\mathfrak{G}}
\newcommand{\Fh}{\mathfrak{h}}
\newcommand{\Fm}{\mathfrak{m}}
\newcommand{\Fn}{\mathfrak{n}}
\newcommand{\Fz}{\mathfrak{z}}

\newcommand{\CA}{\mathcal{A}}
\newcommand{\CB}{\mathcal{B}}
\newcommand{\CO}{\mathcal{O}}
\newcommand{\CZ}{\mathcal{Z}}

\DeclareMathAlphabet{\mathbbmsl}{U}{bbm}{m}{sl}
\newcommand{\II}{\mathbbmsl{I}} 

\newcommand{\op}{\operatorname}
\DeclareMathOperator{\DR}{DR}
\DeclareMathOperator{\Frac}{Frac}
\DeclareMathOperator{\Id}{Id}
\DeclareMathOperator{\ord}{ord}
\DeclareMathOperator{\Tr}{Tr}

\renewcommand{\hat}{\widehat}
\renewcommand{\tilde}{\widetilde}

\title{Dynamical Deformations of Algebras}
\author{Jonas T. Hartwig}
\date{}

\address[Jonas T. Hartwig]{Department of Mathematics, Iowa State University, Ames, IA 50011, USA}
\thanks{The author was supported in part by the Army Research Office grant W911NF-24-1-0058. The author used Claude (Anthropic) to expand a draft of this paper based on the author's written notes. The author has verified the content and takes full responsibility for it.}

\begin{document}
\begin{abstract}
Let $\mathfrak{g}$ be a split reductive Lie algebra, or a basic classical Lie superalgebra, with Cartan subalgebra $\mathfrak{h}$, acting by derivations on an associative (super)algebra $B$. The corresponding reduction algebra (also known as Mickelsson, Zhelobenko or transvector algebra) is usually defined over a localization of $U(\mathfrak{h})$.
We show that its structure constants belong to a smaller ring, the local ring $R$ of rational functions on $\mathfrak{h}^\ast$ that are regular at infinity. It is invariant under translations.
Therefore the reduction algebra contains an order over $R$ which is a deformation of $B$, filtered by the order of vanishing at infinity.
It can be truncated, which to first order gives a simple uniform formula for the product, and it can be completed.
We prove that if $\mathfrak{g}$ acts on $B$ by inner derivations, then the completed deformation is trivial, and we give an explicit trivialization.
As an application we show that if $\mathfrak{g}$ is reductive, or basic classical with semisimple even part, then the center of the diagonal reduction algebra is generated, over the field of fractions of $U(\mathfrak{z})$, by the image of $\mathcal{Z}(\mathfrak{g})\otimes\mathcal{Z}(\mathfrak{g})$, where $\mathfrak{z}$ is the center of $\mathfrak{g}$ and $\mathcal{Z}(\mathfrak{g})$ is the center of $U(\mathfrak{g})$. We use this to prove a conjecture of Khoroshkin and Ogievetsky for $\mathfrak{gl}_n$. In the super case we also describe the ghost center.
\end{abstract}
\maketitle

\section{Introduction}

\subsection{Deformations of algebras}
Hochschild \cite{Hoc1945} introduced the cohomology groups $HH^n(B)$ of an associative algebra $B$. Gerstenhaber \cite{Ger1964} showed that they control the deformations of $B$. The first order term of a deformation $b\ast b'=bb'+\hbar\mu_1(b,b')+\cdots$ is a Hochschild $2$-cocycle, equivalent deformations give cohomologous cocycles, and if $HH^2(B)=0$ then all formal deformations of $B$ are trivial. He also developed a version of the theory for filtered rings \cite{Ger1966}. Gerstenhaber and Schack \cite{GerSch1990} extended the theory to bialgebras, which includes quantum groups.

In this paper we study a family of deformations that come from Lie theory. The input is an associative (super)algebra $B$ with an action by derivations of a reductive Lie algebra $\Fg$, or a basic classical Lie superalgebra, over a field $\F$ of characteristic zero. The output is an associative product $\diamond$ on $R\otimes B$, where $R$ is a certain commutative local ring with residue field $\F$, such that $B$ is recovered at the closed point. What makes these deformations different from formal deformations is that the parameters in $R$ do not commute with $B$. Let $\Fh$ be a Cartan subalgebra of $\Fg$. The elements of $R$ are functions on $\Fh^\ast$, and if $b\in B$ has weight $\mu$, then
\begin{equation}
b\diamond r(\la)=r(\la-\mu)\diamond b,\qquad r\in R .
\end{equation}
For this reason we call them \emph{dynamical} deformations.

\subsection{The dynamical Yang--Baxter equation}
The word dynamical refers to the dynamical Yang--Baxter equation, in which the arguments of the $R$-matrix are shifted in the same way. It goes back to Gervais and Neveu \cite{GerNev1984} and Felder \cite{Fel1995}. Etingof and Varchenko \cite{EtiVar1998a} classified the solutions of its classical limit, the classical dynamical Yang--Baxter equation, in analogy with the work of Belavin and Drinfeld on classical $r$-matrices. The simplest rational solution is
\begin{equation}\label{eq:EV}
r(\la)=\sum_{\be\in\De_+}\frac{e_\be\wedge e_{-\be}}{(\la,\be)} .
\end{equation}
They studied the corresponding quantum objects in \cite{EtiVar1998b,EtiVar1999}. Arnaudon, Buffenoir, Ragoucy and Roche \cite{ArnBufRagRoc1998} constructed universal solutions from a dynamical twist $J(\la)$, which satisfies a shifted $2$-cocycle equation.

Dynamical twists have been used before to deform algebras. Alekseev and Lachowska \cite{AleLac2005} considered the canonical element $F_\la$ of the Shapovalov pairing. They showed that for a fixed nonsingular character $\chi$ the element $F_{c\chi}$ is regular at $c=\infty$, and that its expansion in $\hbar=c^{-1}$ gives an invariant $\ast$-product on a coadjoint orbit. Donin and Mudrov \cite{DonMud2005,DonMud2006} developed a general theory over an arbitrary base, and used it for equivariant quantization of vector bundles on coadjoint orbits. Their notion of a dynamical associative algebra is essentially a product on $B\otimes L$ of the kind described above, where $L$ is the base algebra.

\subsection{Reduction algebras}
Our motivation is different. Reduction algebras, also known as Mickelsson, Zhelobenko, step or transvector algebras \cite{Mic1973,Zhe1989}, act on the space of highest weight vectors in a representation. Their product can be computed by the extremal projector $P$ of Asherova, Smirnov and Tolstoy \cite{AshSmiTol1971,Tol2011}, as we recall in Section \ref{sec:prelim}. Khoroshkin \cite{Kho2004} showed that $P$ is equivalent to the dynamical twist. So reduction algebras are dynamical objects, and each module algebra $B$ over $U(\Fg)$ gives rise to one. They are usually defined over a localization of $U(\Fh)$, and their structure constants are complicated rational functions, see \cite{KhoOgi2011,Har2026b}.

There is a long tradition in the theory of quantum groups of simplifying problems by linearizing them. In that spirit Chemla \cite{Che1997} studied the classical analog of the extremal projector. The starting point of this paper was the observation that if we replace $h$ by $ch$ for $h\in\Fh$ and expand at $c=\infty$, then most of the technicalities in the definition of $P$ disappear to first order.

\subsection{Main results}
Each structure constant in a reduction algebra is a rational function on $\Fh^\ast$ which has a limit in $\F$ when the coordinates, in any basis, are rescaled to infinity at arbitrary rates. In Section \ref{sec:reg} we define, for any finite-dimensional vector space $V$ over $\F$, the ring $\CO(V)_\infty$ of rational functions with this property. We call them regular at infinity. It is a local ring with residue field $\F$, and it is invariant under all invertible affine transformations of $V$. It contains $1/q$ for every nonconstant polynomial $q$, so we never have to specify a set of denominators. For $\dim V=1$ it is isomorphic to the local ring of the affine line at $0$ by $x\mapsto1/x$, but this isomorphism does not take translations to translations. This is why we work at infinity.

Put $R=\CO(\Fh^\ast)_\infty$. In Section \ref{sec:deformation} we show that the diamond product restricts to $R\otimes B$. The resulting algebra $\CB$ has a decreasing filtration by the order of vanishing at infinity, so it can be truncated and completed. To first order the product is
\begin{equation}\label{eq:intro-first}
a\diamond b\equiv ab-\sum_{\be\in\De_+}\frac{1}{h_\be}\,(a\triangleleft e_{-\be})(e_\be\triangleright b),\qquad a,b\in B,
\end{equation}
where $x\triangleright b=[x,b]$ and $a\triangleleft x=[a,x]$, for $x\in\Fg$, are the left and right actions of $\Fg$ on $B$, given by super brackets in the smash product $B\rtimes U(\Fg)$. If $\Fg$ is a Lie algebra and $B$ is commutative, then the commutator is to first order given by the $r$-matrix \eqref{eq:EV}.

In Section \ref{sec:rigid} we prove that if $\Fg$ acts on $B$ by inner derivations, then $\CB$ becomes trivial after completion, and we give an explicit trivialization (Theorem \ref{thm:rigid}). It is obtained from the ABRR summation formula for the extremal projector in \cite{Har2026a}. This includes the diagonal and differential reduction algebras. It does not mean that $\CB$ itself is trivial, just as the triviality of $U_\hbar(\Fg)$ as a formal deformation of the algebra $U(\Fg)$ does not mean that $U_q(\Fg)$ is trivial. The information is in the position of $\CB$ inside its completion.

In Section \ref{sec:DR} we use this to find the center of the diagonal reduction algebra $\DR(\Fg)$. We show that if $\Fg$ is reductive, or basic classical with semisimple even part, then it is generated by the image of $\CZ(\Fg)\otimes\CZ(\Fg)$ over the field of fractions of $U(\Fz)$, where $\Fz$ is the center of $\Fg$ and $\CZ(\Fg)$ is the center of $U(\Fg)$ (Theorem \ref{thm:center}). For $\Fg=\Fgl_n$ this proves a conjecture of Khoroshkin and Ogievetsky \cite{KhoOgi2017}, and shows that their central elements are determined by their values at infinity, which are the Gelfand invariants (Corollary \ref{cor:KO} and Remark \ref{rem:KO}). In the super case the same theorem describes the ghost center of $\DR(\Fg)$, in the sense of \cite{Gor2000}. For $\Fg=\Fosp(1|2)$ this was done in \cite{HarWil2023}.

\section{Reduction algebras and extremal projectors}\label{sec:prelim}

\subsection{Notation}
Throughout, we work over a field $\F$ of characteristic zero.
Let $\Fg=\Fg_{\bar 0}\oplus\Fg_{\bar 1}=\Fn_-\oplus\Fh\oplus\Fn_+$ be a split reductive Lie algebra or a (finite-dimensional) basic classical Lie superalgebra \cite[§2.8]{FraSciSor2000} with fixed triangular decomposition. (We exclude $\mathfrak{psl}(n|n)$, $n\ge2$, for which a nonempty sum of positive roots can be zero.) In particular $\Fg$ has a non-degenerate invariant supersymmetric bilinear form $(\cdot,\cdot)$, which we fix. All brackets are super brackets. Let $\De_+$ be the set of positive roots of $\Fg$. For $\la\in\Fh^\ast$ let $h_\la\in\Fh$ be the element with $(h_\la,h)=\la(h)$ for $h\in\Fh$, and put $(\la,\mu)=(h_\la,h_\mu)$ for $\la,\mu\in\Fh^\ast$. We choose root vectors $e_{\pm\be}$, $\be\in\De_+$, such that $(e_\be,e_{-\be})=1$. Then $[e_\be,e_{-\be}]=h_\be$.

\subsection{Reduction algebras}
Let $A$ be an associative superalgebra and suppose we are given a homomorphism of associative superalgebras $\varphi:U(\Fg)\to A$. We regard $A$ as a $U(\Fg)$-bimodule using $\varphi$. Let $I=A\Fn_+$, and let $N=\{a\in A\mid Ia\subset I\}$ be the normalizer of $I$. The \emph{reduction algebra} is $N/I$, see e.g. \cite{KhoOgi2008} for the even case and \cite{HarWil2022} for the super case. The point of it is that it acts on the space $V^{\Fn_+}$ of highest weight vectors for any left $A$-module $V$, and therefore plays an important role in representation theory \cite{Mic1973}. The problem is that it is difficult to construct elements of $N$ by hand. On the other hand, the multiplication in $N/I$ is simply induced by that of $A$.

In the double coset realization the situation is the opposite. Consider $A/\II$, where
\begin{equation}
\II=\Fn_-A+A\Fn_+ .
\end{equation}
There is a natural map $N/I\to A/\II$, $a+I\mapsto a+\II$. The remarkable fact is that it is bijective if the image of $U(\Fh)\setminus\{0\}$ in $A$ is invertible and the adjoint action of $\Fn_+$ on $A$ is locally nilpotent. The inverse is given by $a+\II\mapsto Pa+I$, where $P$ is the extremal projector of $\Fg$, see \cite[Proposition 3.2]{KhoOgi2008} and, in the super case, \cite[Section 2]{HarWil2022}. It follows that the map is injective already before localization if $A=B\rtimes U(\Fg)$ is a smash product as in Section \ref{sec:smash}, with $\Fn_+$ acting locally nilpotently on $B$. Indeed, by the PBW theorem $A/I$ is free over $U(\Fh)$, so $N/I$ embeds in its localization. The injectivity was first proved by Mickelsson \cite[Theorem 1]{Mic1973}, in the case when $A=U(\FG)$ for a complex finite-dimensional Lie algebra $\FG$ with a semisimple subalgebra $\Fg$.

After localization, the unique multiplication in $A/\II$ which makes this an algebra isomorphism is the \emph{diamond product}
\begin{equation}
\bar a\diamond \bar b = \overline{aPb},\qquad a,b\in A,
\end{equation}
where $\bar a=a+\II$. In particular it is associative. This can also be seen directly: the map $a+\II\mapsto PaP$ identifies $(A/\II,\diamond)$ with the subalgebra $PAP$ of a completion of $A$, since $PaP\cdot PbP=P(aPb)P$, see \cite[Theorem 1]{Kho2004}. So in $A/\II$ it is trivial to write down elements, but the multiplication is highly non-trivial to compute.

\begin{Example}\label{ex:RA}
\begin{enumerate}[{\rm (a)}]
\item If $\Fg$ is a reductive subalgebra of a Lie algebra $\FG$ and $A$ is a localization of $U(\FG)$, then the reduction algebra is closely related to the branching rule $\FG\downarrow\Fg$. A special case is the diagonal embedding $\Fg\subset\Fg\times\Fg$, for which we get the \emph{diagonal reduction algebra} \cite{KhoOgi2010,KhoOgi2017,HarWil2022}.
\item Let $W$ be a Weyl or Clifford (super)algebra with an oscillator representation $U(\Fg)\to W$ \cite[§2.30]{FraSciSor2000}. The reduction algebras obtained from the diagonal embedding of $\Fg$ in a localization of $W\otimes U(\Fg)$ are called \emph{differential reduction algebras}, see \cite{HerOgi2017,HarWil2025}.
\item There are generalizations of both extremal projectors and reduction algebras to quantum groups and affine Lie algebras, see \cite[§5]{Tol2011} and for example \cite{AshMud2015}.
\end{enumerate}
\end{Example}

\subsection{Why smash products}\label{sec:smash}
In this paper $A$ is always a localization of a smash product $B\rtimes U(\Fg)$, where $\Fg$ acts on $B$ by derivations. Everything else is a quotient of this. Namely, let $\om:U(\Fg)\to B$ be a homomorphism and let $\Fg$ act on $B$ by $x\cdot b=[\om(x),b]$. Then we have an algebra map $B\rtimes U(\Fg)\to B$ given by $b\mapsto b$ and $x\mapsto\om(x)$, and a commutative triangle
\begin{equation}
\begin{tikzcd}
	U(\Fg) \arrow[r]\arrow[rd,"\om"'] & B\rtimes U(\Fg) \arrow[d]\\
	& B
\end{tikzcd}
\end{equation}
It maps $\II$ to $\II$. So if it extends to the localizations, then the reduction algebra associated to $\om$ is a quotient of the one associated to $B\rtimes U(\Fg)$. The advantages of the smash product are that $U(\Fg)$ is always embedded, so that we can localize, and that there are no relations between $\Fh$ and $B$ except for the weights. Therefore we always get a flat deformation.

\subsection{The extremal projector}\label{sec:projector}
The extremal projector is usually written as a product
\begin{equation}
P=\prod_{\be} P_\be,\qquad P_\be=\sum_{n=0}^\infty \frac{(-1)^n}{n!} \frac{1}{g_{\be,n}(h_\be)}\, e_{-\be}^n e_{\be}^n,
\end{equation}
where $g_{\be,n}$ is a polynomial of degree $n$ in one variable (for $\Fg$ a Lie algebra). There are several details that one has to deal with here. The product should be taken in a convex ordering of the positive roots, the polynomials $g_{\be,n}$ involve shifts that depend on the whole root system \cite{AshSmiTol1971,Zhe1989}, and one has to compute higher powers of the adjoint action of $e_{\pm\be}$ to find diamond products \cite{KhoOgi2008}. We will instead use the ABRR summation formula \cite[Corollary 7.1]{Har2026a}, which comes from the linear equation for the dynamical twist in \cite{ArnBufRagRoc1998} and the relation between the twist and $P$ in \cite{Kho2004}:
\begin{equation}\label{eq:cen-P}
P=\sum_{\ell\ge0}P_\ell,\qquad P_\ell=\sum_{i_1,\ldots,i_\ell}f^{i_1}\cdots f^{i_\ell}\,\Psi(\be_{i_1},\ldots,\be_{i_\ell})\,e_{i_\ell}\cdots e_{i_1}.
\end{equation}
Here $\{e_i\}$ is the basis $\{e_\be\mid\be\in\De_+\}$ of $\Fn_+$, $\be_i$ is the weight of $e_i$, and $\{f^i\}$ is the dual basis of $\Fn_-$, $(e_i,f^j)=\delta_{ij}$. The coefficients are defined as follows, in the notation of \cite{Har2026a,Har2026b}. Let $\Om=\Om_0+\sum_if^ie_i$, $\Om_0\in U(\Fh)$, be half of the quadratic Casimir of $\Fg$. For $\la\in\Fh^\ast$ let $r\mapsto r^\la$ be the automorphism of the field of fractions $U'(\Fh)$ of $U(\Fh)$ with $h^\la=h+\la(h)$ for $h\in\Fh$. For a nonzero sum $\la$ of positive roots put
\begin{equation}\label{eq:psi}
\psi_\la=\frac{1}{\Om_0^\la-\Om_0}=\frac{1}{h_\la+(\rho,\la)+\frac12(\la,\la)},
\end{equation}
where $\rho$ is half the sum of the even positive roots minus half the sum of the odd positive roots. Then for positive roots $\ga_1,\ldots,\ga_\ell$
\begin{equation}\label{eq:Psi}
\Psi(\ga_1,\ldots,\ga_\ell)=(-1)^\ell\bigl(\psi_{\ga_1}\psi_{\ga_1+\ga_2}\cdots\psi_{\ga_1+\cdots+\ga_\ell}\bigr)^{-(\ga_1+\cdots+\ga_\ell)},
\end{equation}
and $\Psi=1$ for $\ell=0$. Without the shift this is the coefficient $P_\Fg(\ga_1,\ldots,\ga_\ell)$ in \cite{Har2026a}, which is written to the left of the $f$'s. We write the coefficients in the middle, between the $f$'s and the $e$'s, as in the inverse formula in \cite{Har2026b}, and this gives the shift. For $\ell=1$ we have
\begin{equation}
\Psi(\be)=-\psi_\be^{-\be}=-\frac{1}{h_\be+(\rho,\be)-\frac12(\be,\be)},
\end{equation}
which is $-\varphi_\be$ in the notation of \cite{Har2026b}. All we need in most of the paper is that $\Psi(\ga_1,\ldots,\ga_\ell)$ is, up to sign, a product of $\ell$ factors $1/(h_\la+a)$, where $a\in\F$ and $\la$ is a nonzero sum of positive roots. We have
\begin{equation}
\Fn_+P=0=P\Fn_-,\qquad P^2=P .
\end{equation}

\section{Functions regular at infinity}\label{sec:reg}
Let $V$ be a finite-dimensional vector space over $\F$. Let $\F[V]=S(V^\ast)$ be the algebra of polynomial functions on $V$ and $\F(V)$ its field of fractions. We want to consider rational functions that have a limit in $\F$ when the coordinates, in any basis, are rescaled to infinity at arbitrary rates. This is made precise as follows.

Let $x=(x_1,\ldots,x_n)$ be a basis of $V^\ast$ and let $m=(m_1,\ldots,m_n)\in\Z_{>0}^n$. For $f\in\F(V)=\F(x_1,\ldots,x_n)$ put
\begin{equation}
f_{x,m}(\hbar)=f(\hbar^{-m_1}x_1,\ldots,\hbar^{-m_n}x_n)\in\F(V)(\hbar),
\end{equation}
and let $\ord_{x,m}(f)\in\Z\cup\{\infty\}$ be the order of vanishing of $f_{x,m}$ at $\hbar=0$. If $f=p/q$, then
\begin{equation}
\ord_{x,m}(f)=\deg_{x,m}q-\deg_{x,m}p,
\end{equation}
where $\deg_{x,m}$ is the degree for which $x_i$ has degree $m_i$.

\begin{Definition}\label{def:R}
We say that $f\in\F(V)$ is \emph{regular at infinity} if for every basis $x$ of $V^\ast$ and every $m\in\Z_{>0}^n$ the function $f_{x,m}$ has no pole at $\hbar=0$, and its value there belongs to $\F$. The ring of functions regular at infinity is denoted by $\CO(V)_\infty$.
\end{Definition}

For $\dim V=1$ this is the ring of all $p/q$ with $\deg p\le\deg q$.

\begin{Lemma}\label{lem:R}
\begin{enumerate}[{\rm (a)}]
\item If $f$ is regular at infinity, then the value $f(\infty):=f_{x,m}(0)\in\F$ is independent of $x$ and $m$.
\item $\CO(V)_\infty$ is a local ring with residue field $\F$. Its maximal ideal $\Fm$ is the set of $f$ with $f(\infty)=0$.
\item $\CO(V)_\infty$ is invariant under all invertible affine transformations of $V$, in particular under all translations, and $f(\infty)$ is too.
\item $1/q\in\Fm$ for every nonconstant polynomial $q\in\F[V]$. In particular $\F(V)$ is generated by its subrings $\F[V]$ and $\CO(V)_\infty$. If $\xi,\eta\in V^\ast$ are linearly independent, then $\xi/\eta\notin\CO(V)_\infty$.
\end{enumerate}
\end{Lemma}
\begin{proof}
Let $f=p/q$. Fix $x$, and let $p_{[m]}$ be the sum of the terms of $p$ of highest $\deg_{x,m}$. Then $f_{x,m}(0)=L\neq0$ if and only if $p_{[m]}=Lq_{[m]}$, and $f_{x,m}(0)=0$ if and only if $\deg_{x,m}p<\deg_{x,m}q$. The cone $\mathbb{R}_{>0}^n$ is a finite disjoint union of relatively open rational cones on which $p_{[m]}$ and $q_{[m]}$ are constant. If one of these cones is in the closure of another, then the polynomials for the second are obtained from those for the first by taking highest terms again. So either condition passes from the first cone to the second, with the same $L$. Since $\mathbb{R}_{>0}^n$ is connected, $f_{x,m}(0)$ is independent of $m$. For $m=(1,\ldots,1)$ it is independent of $x$, because the total degree is. This proves (a). Then $f\mapsto f(\infty)$ is a homomorphism to $\F$, and if $f(\infty)\neq0$ then $1/f$ is regular at infinity, which proves (b). Invariance under $\op{GL}(V)$ is clear, since it permutes the bases of $V^\ast$. A translation does not change $p_{[m]}$ and $q_{[m]}$, because all $m_i>0$. This proves (c). In (d), $q$ has positive degree for all $x$ and $m$, and for $m=(1,\ldots,1)$ the function $\xi/\eta$ has the value $\xi/\eta\notin\F$.
\end{proof}

\begin{Remark}
It is not enough to consider one basis. For example, the function $x_1/(x_1+x_2)^2$ satisfies the condition for the basis $(x_1,x_2)$ and all $m$. But in the basis $(y_1,y_2)=(x_1,x_1+x_2)$ it is equal to $y_1/y_2^2$, which has a pole at $\hbar=0$ for $m=(3,1)$. Nor is it enough to require that $f(\hbar_1^{-1}x_1,\ldots,\hbar_n^{-1}x_n)$ has no pole along $\hbar_i=0$ for each $i$ separately. This just means that $f$ has degree at most zero in each variable $x_i$, and allows $x_1/(x_1+x_2)$.
\end{Remark}

We measure how fast a function tends to its limit by the following ideals, $k\ge0$:
\begin{equation}
\CO(V)_{\infty,k}=\{f\in\CO(V)_\infty\mid \ord_{x,m}(f)\ge k\min(m_1,\ldots,m_n)\text{ for all $x$ and $m$}\}.
\end{equation}
From now on let $V=\Fh^\ast$, so that $\F[V]=S(\Fh)=U(\Fh)$, and write
\begin{equation}
R=\CO(\Fh^\ast)_\infty,\qquad R_k=\CO(\Fh^\ast)_{\infty,k}.
\end{equation}
By Lemma \ref{lem:R}(c) these do not depend on any choices, and they are invariant under the Weyl group. The only other ring of functions that we need is the field of fractions $U'(\Fh)=\F(\Fh^\ast)$ of $U(\Fh)$, which by Lemma \ref{lem:R}(d) is generated by $U(\Fh)$ and $R$. We consider it with the filtration by total degree,
\begin{equation}
U'(\Fh)_k=\{p/q\mid\deg q-\deg p\ge k\},\qquad k\in\Z,
\end{equation}
which corresponds to $m=(1,\ldots,1)$. In terms of the parameter $c=\hbar^{-1}$ this is the order of vanishing of $f(c\la)$ at $c=\infty$.

\begin{Lemma}\label{lem:filtration}
We have $R=R_0\supset R_1\supset\cdots$, $\bigcap_kR_k=0$, $R_jR_k\subset R_{j+k}$ and $R_k\subset U'(\Fh)_k$. If $h\in\Fh$ is nonzero, then $1/(h+a)\in R_1$ for all $a\in\F$. If $\partial$ is a directional derivative on $\Fh^\ast$, then $\partial R_k\subset R_{k+1}$ and $\partial U'(\Fh)_k\subset U'(\Fh)_{k+1}$. In particular, translations act trivially on $R_k/R_{k+1}$ and $U'(\Fh)_k/U'(\Fh)_{k+1}$.
\end{Lemma}
\begin{proof}
The first statements are clear, and $\deg_{x,m}h\ge\min(m_1,\ldots,m_n)$ if $h\neq0$. The derivative $\partial/\partial x_i$ lowers $\deg_{x,m}$ by at least $m_i$, and it annihilates $f(\infty)$. This gives the statement about derivatives, and the last one follows by Taylor's formula.
\end{proof}

\section{The deformation}\label{sec:deformation}

Let $B$ be an associative (super)algebra with an action of $\Fg$ by (super)derivations. Equivalently, $B$ is a module algebra over the Hopf algebra $U(\Fg)$. We assume that $B$ is spanned by weight vectors with respect to $\Fh$, and that $\Fn_+$ acts locally nilpotently on $B$.

\subsection{The algebra $\CB$}
Let $A$ be the localization of $B\rtimes U(\Fg)$ at $U(\Fh)\setminus\{0\}$, and put $\II=\Fn_-A+A\Fn_+$. By the PBW theorem,
\begin{equation}
A/\II\cong U'(\Fh)\otimes B .
\end{equation}
Consider the extremal projector \eqref{eq:cen-P}. By Lemma \ref{lem:filtration},
\begin{equation}
\Psi(\be_{i_1},\ldots,\be_{i_\ell})\in R_\ell\subset U'(\Fh)_\ell .
\end{equation}
In $B\rtimes U(\Fg)$ we have $[x,b]=x\cdot b$ for $x\in\Fg$, $b\in B$. So for $b,b'\in B$ the diamond product is
\begin{equation}\label{eq:defprod}
b\diamond b'=\sum_{\ell\ge0}\sum_{i_1,\ldots,i_\ell}[\cdots[b,f^{i_1}],\cdots,f^{i_\ell}]\;\Psi(\be_{i_1},\ldots,\be_{i_\ell})\;[e_{i_\ell},\cdots,[e_{i_1},b']\cdots],
\end{equation}
where the terms with $\ell$ factors have coefficients in $R_\ell$, also after they are moved to the left, since $R_\ell$ is invariant under translations. The sum is finite, since $\Fn_+$ acts locally nilpotently on $B$. Hence $R\otimes B$ is a subalgebra of $A/\II$, and we define
\begin{equation}
\CB=(R\otimes B,\diamond).
\end{equation}
The subspaces $R_k\otimes B$ and $\Fm\otimes B$ are ideals of $\CB$, and $\CB/(\Fm\otimes B)\cong B$. So $\CB$ is a deformation of $B$, and we may consider its truncations $\CB/(R_k\otimes B)$ and its completion
\begin{equation}
\hat\CB=\varprojlim_k\ (R\otimes B)/(R_k\otimes B).
\end{equation}

As a left $R$-module $\CB$ is free, since a basis of $B$ over $\F$ is a basis of $R\otimes B$ over $R$. If we extend the scalars from $R$ to $U'(\Fh)$ we get $A/\II$ back. So $\CB$ is an order in the reduction algebra $A/\II$, and this is what gives us the filtration, the truncations and the completion.

\subsection{The first order approximation}\label{sec:first}
The first order approximation of $\CB$ is $\CB/(R_2\otimes B)$. All the technicalities mentioned in Section \ref{sec:projector} disappear here. Indeed, in $R_1/R_2$ we have
\begin{equation}
\frac{1}{h_\be+a}\equiv\frac{1}{h_\be},
\end{equation}
so the shifts do not matter. By Lemma \ref{lem:filtration} the elements of $R_1$ commute with $B$ modulo $R_2\otimes B$, so it does not matter where we write them. Only the terms with $\ell\le1$ in \eqref{eq:cen-P} contribute, so the ordering of the roots is irrelevant, and we do not need higher powers of the adjoint action. We may write this as
\begin{equation}\label{eq:1st-order-P}
P\equiv 1-\sum_{\be\in\De_+}\frac{1}{h_\be}\,e_{-\be}e_\be.
\end{equation}
For $x\in\Fg$ and $a,b\in B$ write $x\triangleright b=[x,b]=x\cdot b$ and $a\triangleleft x=[a,x]=-(-1)^{|a||x|}\,x\cdot a$, where $|\cdot|$ is the parity. These are left and right actions of $\Fg$ on $B$ by (super)derivations. We get from \eqref{eq:defprod}:

\begin{Proposition}\label{prop:first}
For all $a,b\in B$ we have
\begin{equation}\label{eq:first}
a\diamond b\equiv ab-\sum_{\be\in\De_+}\frac{1}{h_\be}\,(a\triangleleft e_{-\be})(e_\be\triangleright b)\pmod{R_2\otimes B}.
\end{equation}
The coefficient $\mu_1:B\otimes B\to (R_1/R_2)\otimes B$ of first order is a Hochschild $2$-cocycle.
\end{Proposition}
\begin{proof}
It remains to prove the last statement. Let $\be\in\De_+$ and $\nu(a,b)=(a\triangleleft e_{-\be})(e_\be\triangleright b)$. For homogeneous $a,b,c\in B$ put $\ep=(-1)^{|\be||b|}$, where $|\be|$ is the parity of $e_{\pm\be}$. Then
\begin{equation}
(ab)\triangleleft e_{-\be}=a(b\triangleleft e_{-\be})+\ep\,(a\triangleleft e_{-\be})b,\qquad
e_\be\triangleright(bc)=(e_\be\triangleright b)c+\ep\,b(e_\be\triangleright c).
\end{equation}
Therefore all terms cancel in $a\nu(b,c)-\nu(ab,c)+\nu(a,bc)-\nu(a,b)c$, so $\nu$ is a $2$-cocycle.
\end{proof}

Suppose that $B$ is (super)commutative. Then \eqref{eq:first} gives, for homogeneous $a,b\in B$,
\begin{equation}
a\diamond b-(-1)^{|a||b|}\,b\diamond a\equiv-\sum_{\be\in\De_+}\frac{1}{h_\be}\bigl((a\triangleleft e_{-\be})(e_\be\triangleright b)-(-1)^{|\be|}(a\triangleleft e_\be)(e_{-\be}\triangleright b)\bigr).
\end{equation}
If $\Fg$ is a Lie algebra, this is, up to sign, the bracket on $B$ defined by the classical dynamical $r$-matrix \eqref{eq:EV}. The cocycle $\mu_1$ is even, and the coboundary of an even linear map on a (super)commutative algebra, with values in a (super)symmetric bimodule, is (super)symmetric. So $\mu_1$ is not a coboundary if this bracket is nonzero. For example, let $\Fg=\Fsl_2$ and $B=S(V)=\F[x,y]$, where $V$ is the natural representation. Then $x\diamond y-y\diamond x\equiv\frac{1}{h}xy$, up to normalization, so the deformation is nontrivial already to first order.

In view of this we think of \eqref{eq:first} as a classical analog of the diamond product, and call $\CB/(R_2\otimes B)$ the \emph{classical reduction algebra}. If we use the parameter $c$ and write $h_\be=c\,\tilde h_\be$ and $\hbar=c^{-1}$, then \eqref{eq:1st-order-P} takes the form
\begin{equation}
P=1-\hbar\sum_{\be\in\De_+}\frac{1}{\tilde h_\be}\,e_{-\be}e_\be+\CO(\hbar^2),
\end{equation}
as in \cite[Remark 3.5]{HarWil2025}. For $\hbar=1$ we have the usual projector, and $\hbar\to0$ is the critical limit in which $P\to1$. This is the classical extremal projector, which was considered from the point of view of Poisson geometry in \cite{Che1997}.

\section{Rigidity for inner actions}\label{sec:rigid}

In this section we show that if $\Fg$ acts on $B$ by inner derivations, then the deformation $\CB$ of $B$ becomes trivial after completion.

Let $\om:U(\Fg)\to B$ be a homomorphism, such that the action $x\cdot b=[\om(x),b]$ of $\Fg$ on $B$ satisfies the assumptions in Section \ref{sec:deformation}. This covers the diagonal and differential reduction algebras in Example \ref{ex:RA}, and by Section \ref{sec:smash} the other reduction algebras in Example \ref{ex:RA}(a) are quotients of algebras of this kind.

Let $A$ and $\II$ be as in Section \ref{sec:deformation}. We first work over $U'(\Fh)$, because it contains $\Fh$, and return to $R$ in Corollary \ref{cor:rigidR}. Let
\begin{equation}
\CB'=(U'(\Fh)\otimes B,\diamond)\cong A/\II,\qquad \hat\CB'=\varprojlim_k\ (U'(\Fh)\otimes B)/(U'(\Fh)_k\otimes B).
\end{equation}

Let $\hat U'(\Fh)$ be the completion of $U'(\Fh)$ with respect to the subspaces $U'(\Fh)_k$. For example, if $\Fg=\Fsl_2$ then $U'(\Fh)=\F(h)$, and $\hat U'(\Fh)=\F((h^{-1}))$ is the field of formal Laurent series in $h^{-1}$. In this case $R$ consists of all $p/q\in\F(h)$ with $\deg p\le\deg q$, and its completion is the ring of formal power series $\F[[h^{-1}]]$.

Let $\hat U'(\Fh)\hat\otimes B$ be the completion of $U'(\Fh)\otimes B$, with respect to the subspaces $U'(\Fh)_k\otimes B$, with the \emph{undeformed} product, where $U'(\Fh)$ is central. We write $\mu$ for the variable of this copy of $U'(\Fh)$. For $r\in U'(\Fh)$ define $r(\mu+\om)\in\hat U'(\Fh)\hat\otimes B$ by the Taylor expansion
\begin{equation}\label{eq:cen-taylor}
r(\mu+\om)=\sum_{m}\frac{1}{m!}\,(\partial^mr)(\mu)\;\om(H)^m,
\end{equation}
where $H=(H_1,H_2,\ldots)$ is a basis of $\Fh$, and the sum is over multi-indices $m$. It converges since $\partial^mU'(\Fh)_k\subset U'(\Fh)_{k+|m|}$. For example, $H_j\mapsto\mu(H_j)+\om(H_j)$.

\begin{Theorem}\label{thm:rigid}
There is an isomorphism of filtered algebras $\Theta:\hat\CB'\to\hat U'(\Fh)\hat\otimes B$, given for $r\in U'(\Fh)$ and $b\in B$ by
\begin{multline}\label{eq:Theta}
\Theta(r\,b)=r(\mu+\om)\sum_{\ell\ge0}\sum_{i_1,\ldots,i_\ell}[\cdots[b,\om(f^{i_1})],\cdots,\om(f^{i_\ell})]\\
{}\cdot\Psi(\be_{i_1},\ldots,\be_{i_\ell})(\mu+\om)\;\om(e_{i_\ell})\cdots\om(e_{i_1}).
\end{multline}
Here $\Psi(\be_{i_1},\ldots,\be_{i_\ell})$ are the coefficients \eqref{eq:Psi} of the extremal projector.
It induces the identity on the associated graded spaces. In particular $\Theta(b)\equiv b$ modulo $\hat U'(\Fh)_1\hat\otimes B$.
\end{Theorem}
The formula for $\Theta(b)$ has the same form, and the same coefficients, as the ABRR summation formula \eqref{eq:cen-P} from \cite{Har2026a}: the factors $f^i$ act by commutators with $\om(f^i)$ from the right, $h\in\Fh$ is replaced by $\mu(h)+\om(h)$, and $e_i$ by $\om(e_i)$. The proof explains why.
\begin{proof}
Let $\Fg'$ be a second copy of $\Fg$, supercommuting with $B$, let $x'\in\Fg'$ correspond to $x\in\Fg$, and let $M$ be the universal Verma module of $\Fg'$ with highest weight $\mu$ and generator $1_M$. Then $A$ acts on (a completion of) $W=B\otimes M$, where $B$ acts by left multiplication and $x\in\Fg$ by $\om(x)+x'$. Since $f(b\otimes m)=\om(f)b\otimes m\pm b\otimes f'm$ for $f\in\Fn_-$, we have
\begin{equation}
W/\Fn_-W\cong U'(\Fh)\otimes B,\qquad\text{represented by the vectors }b\otimes1_M .
\end{equation}
Put $v=1\otimes1_M$. On $v$ the element $h\in\Fh$ acts by $\om(h)+\mu(h)$ and $e\in\Fn_+$ acts by $\om(e)$. Modulo $\Fn_-W$ each $f^{i}$ in $bP_\ell v$ can be absorbed into $b$ by a commutator. So \eqref{eq:Theta} says that
\begin{equation}
\Theta(a)=[aPv]\in W/\Fn_-W .
\end{equation}

\emph{Convergence.} A positive power of $\mu$ is only obtained when a factor $e'$ meets a factor $f'$. In $P_\ell\,b\,P_{\ell'}v$ there are $\ell$ factors of the first kind to the left of at most $\ell'$ factors of the second kind, so this expression has order at least $\ell+\ell'-\min(\ell,\ell')=\max(\ell,\ell')$. Hence the double series $\sum_{\ell,\ell'}P_\ell\,b\,P_{\ell'}v$ converges and can be summed in any order. Likewise $eP_\ell v$ has order at least $\ell-1$, and for a fixed product $\underline f$ of $s$ elements of $\Fn_-$, $P_\ell\underline f(b\otimes1_M)$ has order at least $\ell-s$. So the identities $\Fn_+P=0=P\Fn_-$ can be used on such vectors.

\emph{Homomorphism.} Let $b,b'\in B$. Since $ePv=0$ for $e\in\Fn_+$, we have $[e,b']Pv=eb'Pv$. Together with the absorption of $\Fn_-$ this gives $\Theta(b\diamond b')=[bPb'Pv]$. On the other hand, since $P\Fn_-=0$, the factors $f^i$ in $P\,b'P_{\ell'}v$ can be absorbed into $b'$, so
\begin{equation}
P\,b'Pv=P\,(\Theta(b')\otimes1_M).
\end{equation}
The operators $b$ and $P$ commute with right multiplication by $B$ and by functions of $\mu$. So $[bP(u\otimes1_M)]=\Theta(b)u$ for $u\in\hat U'(\Fh)\hat\otimes B$, and $\Theta(b\diamond b')=\Theta(b)\Theta(b')$. The relations that involve $r\in U'(\Fh)$ hold because $r=r(h)$ acts on $W/\Fn_-W$ as left multiplication by $r(\mu+\om)$.

\emph{Bijectivity.} The terms with $\ell\ge1$ have order at least $1$, and $r(\mu+\om)\equiv r(\mu)$ modulo $\hat U'(\Fh)_{k+1}\hat\otimes B$ for $r\in U'(\Fh)_k$. So $\Theta$ induces the identity on the associated graded spaces, and both sides are complete.
\end{proof}

\begin{Corollary}\label{cor:rigidR}
Let $\hat R=\varprojlim R/R_k$. Then \eqref{eq:Theta} also defines an isomorphism $\hat\CB\to\hat R\hat\otimes B$. In particular $\CB/(R_k\otimes B)\cong(R/R_k)\otimes B$ for all $k$, where $R/R_k$ is central on the right hand side.
\end{Corollary}
\begin{proof}
By Lemma \ref{lem:filtration} the series \eqref{eq:cen-taylor} and \eqref{eq:Theta} converge with respect to the ideals $R_k$. Expanding all factors $1/(h_\la+a)$ in powers of $1/h_\la\in R_1$, the identity $\Theta(b\diamond b')=\Theta(b)\Theta(b')$ becomes a collection of identities between homogeneous polynomials in the functions $1/h_\la$, one for each degree. They hold by Theorem \ref{thm:rigid}. The rest of the proof is the same.
\end{proof}

\begin{Remark}\label{rem:rigid}
For $B=U(\Fg)$, $\Fg$ a semisimple Lie algebra, a trivialization is expected, since $HH^2(U(\Fg))\cong H^2(\Fg,U(\Fg))=0$ by Whitehead's lemma. The situation is similar to that of quantum groups: $U_\hbar(\Fg)\cong U(\Fg)[[\hbar]]$ as algebras, but this does not mean that $U_q(\Fg)$ is trivial. The uncompleted algebra is not isomorphic to the undeformed one in general, see Remark \ref{rem:nontrivial}. If the action of $\Fg$ on $B$ is not inner, for example if $B=S(V)$, then there is no map $\om$, and the deformation can be nontrivial already to first order, see Section \ref{sec:first}.
\end{Remark}

In particular, if the action is inner then the classical reduction algebra $\CB/(R_2\otimes B)$ is isomorphic to $(R/R_2)\otimes B$, and the cocycle in Proposition \ref{prop:first} is a coboundary.

\begin{Corollary}\label{cor:centercompleted}
The center of $\hat\CB'$ is $\Theta^{-1}(\hat U'(\Fh)\hat\otimes\CZ(B))$, where $\CZ(B)$ is the center of $B$.
\end{Corollary}

\begin{Example}\label{ex:cen-sl2}
Let $\Fg=\Fsl_2$, $B=U(\Fsl_2)$, and write $h$ for the dynamical variable and $e^L,f^L,h^L$ for the generators of $B$. Then $\Theta(h)=\mu+h^L$ and
\begin{equation}
\Theta(e^L)=e^L-\mu^{-1}h^Le^L+\cdots,\qquad \Theta(f^L)=f^L,\qquad \Theta(h^L)=h^L+2\mu^{-1}f^Le^L+\cdots,
\end{equation}
where the dots stand for terms of order at least $2$. So to first order the relations of the diagonal reduction algebra (where we drop the superscript $L$),
\begin{equation}
[e,f]=h-th^2,\qquad [h,e]=2e-2the,\qquad [h,f]=-2f+2tfh,\qquad t^2=0,
\end{equation}
with $t$ central, are satisfied by $e-the$, $f$, $h+2tfe$ in $U(\Fsl_2)[t]/(t^2)$.
\end{Example}

\section{The center of the diagonal reduction algebra}\label{sec:DR}

In this section $\Fg$ is a split reductive Lie algebra, or a basic classical Lie superalgebra whose even part $\Fg_{\bar0}$ is semisimple. The second case consists of $\Fosp(m|2n)$ with $m\neq2$, $D(2,1;\al)$, $G(3)$ and $F(4)$, see \cite{FraSciSor2000}. Let $\Fz$ be the center of $\Fg$, which is zero in the second case. In both cases $\Fz$ is the set of all $h\in\Fh$ on which all even roots vanish.

\subsection{From the completion to the reduction algebra}
After completion the center is as large as possible. The center of the reduction algebra itself is found by asking which elements of $\hat U'(\Fh)\hat\otimes\CZ(B)$ come from elements that are finite, that is, from $U'(\Fh)\otimes B$ rather than its completion.

Let $B=U(\Fg)$ and $\om=\Id$. We write $\CZ(\Fg)$ for the center of $U(\Fg)$. The \emph{diagonal reduction algebra} is $\DR(\Fg)=\CB'=(U'(\Fh)\otimes U(\Fg),\diamond)$. It contains $\CB$ as an order, and all nonzero elements of $U(\Fh)$ are invertible in it. Here $A\supset U(\Fg)\otimes U(\Fg)$, where $B$ is the first factor, $\Fg$ is embedded diagonally, and $\Fg'$ is the second factor. From now on $W$ denotes the Weyl group of $\Fg_{\bar0}$, with the dot action $w\cdot\la=w(\la+\rho)-\rho$ on $\Fh^\ast$. Let $\ga:U(\Fg)\to U(\Fh)=\F[\Fh^\ast]$ be the projection along $\Fn_-U(\Fg)+U(\Fg)\Fn_+$.

The simple roots of $\Fg$ are linearly independent, so all elements of $U(\Fg)$ and $\DR(\Fg)$ of weight zero are even. In particular central elements are even, since they commute with $\Fh$. The \emph{anticenter} of a superalgebra consists here of the even elements that commute with the even and anticommute with the odd elements, and the \emph{ghost center} is the sum of the center and the anticenter \cite{Gor2000}. Let $\CA(\Fg)$ be the anticenter of $U(\Fg)$.

We need some known facts: the map $\ga$ is injective on $\CZ(\Fg)$ and on $\CA(\Fg)$, and under the dot action the polynomials in $\ga(\CZ(\Fg))$ are $W$-invariant and those in $\ga(\CA(\Fg))$ are $W$-invariant up to signs. For Lie algebras this is part of Harish-Chandra's theorem. In the super case it is proved in the same way, using the action on Verma modules, see \cite[Sections 4.1 and 4.2]{Gor2000}. (The ground field in \cite{Gor2000} is $\C$. But $\Fg$ is defined over a finitely generated subfield of $\F$, which can be embedded in $\C$, and $\CZ(\Fg)$ and $\CA(\Fg)$ are given by linear equations over this subfield, so this holds over $\F$.)

\begin{Lemma}\label{lem:chi}
For $z=\sum_jr_jb_j\in\DR(\Fg)$ with $r_j\in U'(\Fh)$, $b_j\in U(\Fg)$, put
\begin{equation}
\chi_z(\mu,\la)=\sum_jr_j(\mu+\la)\,\ga(b_j)(\la).
\end{equation}
Then $\chi_z$ is the image of $\Theta(z)$ under $1\otimes\ga$, where $r_j(\mu+\la)$ is expanded in powers of $\la$. Moreover, the (super) flip of the two factors of $U(\Fg)\otimes U(\Fg)$ induces an automorphism $\tau$ of $\DR(\Fg)$, and $\chi_{\tau(z)}(\mu,\la)=\chi_z(\la,\mu)$.
\end{Lemma}
\begin{proof}
The terms with $\ell\ge1$ in \eqref{eq:Theta} end with a factor in $\Fn_+$, so they are killed by $\ga$, and $\ga$ is left $U(\Fh)$-linear. The flip preserves the diagonal copy of $\Fg$, hence $\II$, $P$ and $U'(\Fh)$. Finally, $\chi_z$ is the value of $z$ under the projection of the localization of $U(\Fg)\otimes U(\Fg)$ to functions on $\Fh^\ast\times\Fh^\ast$ along $\Fn_-^{(i)}$ on the left and $\Fn_+^{(i)}$ on the right, where $i=1,2$ refers to the two factors. This projection annihilates $\II$ and is symmetric in the two factors.
\end{proof}

\begin{Theorem}\label{thm:center}
Let $\Fg$ be split reductive, or basic classical with $\Fg_{\bar0}$ semisimple, and let $\Fz$ be the center of $\Fg$.
\begin{enumerate}[{\rm (a)}]
\item The center of $\DR(\Fg)$ is generated, as an algebra over $\Frac U(\Fz)$, by the image of $\CZ(\Fg)\otimes\CZ(\Fg)$ under the canonical projection $U(\Fg)\otimes U(\Fg)\to\DR(\Fg)$, $a\mapsto a+\II$.
\item If $\Fg_{\bar1}\neq0$, then the anticenter of $\DR(\Fg)$ is the image of $\CA(\Fg)\otimes\CA(\Fg)$.
\end{enumerate}
The projection is injective on $\CZ(\Fg)\otimes\CZ(\Fg)$ and on $\CA(\Fg)\otimes\CA(\Fg)$. In particular, if $\Fz=0$ then the center of $\DR(\Fg)$ is isomorphic to $\CZ(\Fg)\otimes\CZ(\Fg)$.
\end{Theorem}
\begin{proof}
We first prove (a). Since $\Fz\subset\Fh$ we have $\Frac U(\Fz)\subset U'(\Fh)$, where $\Fz$ is embedded diagonally, and these elements are central in $\DR(\Fg)$. The elements of $\CZ(\Fg)\otimes\CZ(\Fg)$ commute with $P$, so the projection restricts to a homomorphism from $\CZ(\Fg)\otimes\CZ(\Fg)$ to the center. We regard polynomials in $(\mu,\la)$ as elements of $\F[\Fh^\ast]\otimes\F[\Fh^\ast]$. For $a,b\in\CZ(\Fg)$ the image $z$ of $a\otimes b$ has $\chi_z(\mu,\la)=\ga(b)(\mu)\,\ga(a)(\la)$. So composed with $z\mapsto\chi_z$ the homomorphism is injective, with image $\ga(\CZ(\Fg))\otimes\ga(\CZ(\Fg))$. It remains to show that $z\mapsto\chi_z$ is injective on the center, and that if $z$ is central then $\chi_{dz}\in\ga(\CZ(\Fg))\otimes\ga(\CZ(\Fg))$ for some nonzero $d\in U(\Fz)$.

Let $z$ be in the center of $\DR(\Fg)$. Then $z$ is also central in $\hat\CB'$, and by Corollary \ref{cor:centercompleted},
\begin{equation}\label{eq:cen-Thetaz}
\Theta(z)\in\hat U'(\Fh)\hat\otimes\CZ(\Fg).
\end{equation}

\emph{Injectivity.} The maps $\DR(\Fg)\to\hat\CB'$ and $\Theta$ are injective, and $\ga$ is injective on $\CZ(\Fg)$.

\emph{Invariance in $\la$.} By \eqref{eq:cen-Thetaz}, all coefficients in the expansion of $\chi_z(\mu,\la)$ at $\mu=\infty$ belong to $\ga(\CZ(\Fg))$, so they are $W$-invariant. Hence $\chi_z(\mu,w\cdot\la)=\chi_z(\mu,\la)$ for $w\in W$, as an identity between rational functions.

\emph{The denominator.} Write $\chi_z$ in lowest terms. Since the $r_j$ are evaluated at $\mu+\la$, the denominator is of the form $d(\mu+\la)$ for a polynomial $d$ on $\Fh^\ast$. By the invariance in $\la$, for each even root $\be$ we have $d(\mu+s_\be\cdot\la)=c\,d(\mu+\la)$ for some $c\in\F$. The right hand side does not change if we replace $(\mu,\la)$ by $(\mu+\nu,\la-\nu)$, $\nu\in\Fh^\ast$. On the left hand side this adds $\nu-s_\be(\nu)$ to the argument of $d$, and this can be any multiple of $\be$. So $d$ is invariant under translations by multiples of even roots, which means that $d\in S(\Fz)=U(\Fz)$. Then $dz$ is central, and $\chi_{dz}=d(\mu+\la)\chi_z$ is a polynomial.

\emph{Conclusion.} Since $\chi_{dz}$ is a polynomial whose coefficients at $\mu=\infty$ belong to $\ga(\CZ(\Fg))$, it belongs to $\F[\Fh^\ast]\otimes\ga(\CZ(\Fg))$. The element $\tau(dz)$ is also central, and $\chi_{\tau(dz)}(\mu,\la)=\chi_{dz}(\la,\mu)$. So $\chi_{dz}$ belongs to $\ga(\CZ(\Fg))\otimes\F[\Fh^\ast]$ too, and the intersection of these two subspaces is $\ga(\CZ(\Fg))\otimes\ga(\CZ(\Fg))$.

\emph{The anticenter.} If $a,b\in\CA(\Fg)$, then $a\otimes b$ commutes with the even and anticommutes with the odd elements of $U(\Fg)\otimes U(\Fg)$. In particular it commutes with $P$, whose terms are even, so its image is in the anticenter. Conversely, if $z$ is in the anticenter then $\Theta(z)\in\hat U'(\Fh)\hat\otimes\CA(\Fg)$, since $\Theta$ is an isomorphism. The rest of the proof is the same with $\CA(\Fg)$ instead of $\CZ(\Fg)$, because the signs in the $W$-invariance do not affect the argument about $d$.
\end{proof}

\begin{Remark}\label{rem:nontrivial}
If $\Fz=0$, then by Theorem \ref{thm:center} the center of $\DR(\Fg)$ is isomorphic to a subring of a polynomial ring over $\F$, so its units are constants. The center of the undeformed algebra $U'(\Fh)\otimes U(\Fg)$ contains the field $U'(\Fh)$. So $\DR(\Fg)$ is not isomorphic to $U'(\Fh)\otimes U(\Fg)$. For $\Fg=\Fsl_2$, with Casimir $C=2fe+h+\frac12h^2$, the variable $\mu$ is
\begin{equation}
\mu=\Theta\bigl(-1+\sqrt{1+2\,(1\otimes C)}\bigr),
\end{equation}
which exists as a series at infinity, but does not come from $\DR(\Fsl_2)$. In general, if $\Fz=0$, the completion contains all rational functions of $\mu$, but the only ones that come from $\DR(\Fg)$ are the polynomials in $\ga(\CZ(\Fg))$, which come from $1\otimes\CZ(\Fg)$.
\end{Remark}

\subsection{The conjecture of Khoroshkin and Ogievetsky}
Let $\Fg=\Fgl_n$, $E=(e_{ij})$, and let $L$, $K$ and $Q^-$ be the matrices in \cite[Section 4]{KhoOgi2017}.

\begin{Corollary}\label{cor:KO}
In $\DR(\Fgl_n)$ we have, for all $N\ge0$,
\begin{equation}\label{eq:traces}
\Tr(L^NQ^-)=\Tr(E^N)\otimes1+\II,\qquad \Tr(K^NQ^-)=1\otimes\Tr(E^N)+\II .
\end{equation}
The center of $\DR(\Fgl_n)$ is generated by $\Tr(L^NQ^-)$ and $\Tr(K^NQ^-)$, $N=1,\ldots,n$, over $\Frac U(\Fz)$.
\end{Corollary}
\begin{proof}
Let $z=\Tr(L^NQ^-)$, which is central by \cite[Corollary 4.4]{KhoOgi2017}. The entries of $L$ are linear combinations of the generators $s_{ij}=e_{ij}\otimes1+\II$. By the formulas in \cite{KhoOgi2017} the coefficients have order at least $0$, and
\begin{equation}
L_{ij}\equiv s_{ij},\qquad Q^-\equiv1\qquad\text{modulo }U'(\Fh)_1\otimes B .
\end{equation}
So $z$ has order at least $0$. The denominators in these formulas are products of factors $e_{ii}-e_{jj}+k$, $i\neq j$, $k\in\Z$, and no nonconstant product of such factors belongs to $U(\Fz)$. So the denominator $d$ in the proof of Theorem \ref{thm:center} is constant, and $\chi_z(\mu,\la)$ is a polynomial. It has degree $0$ in $\mu$, and therefore $z=y\otimes1+\II$ for some $y\in\CZ(\Fgl_n)$. Modulo $U'(\Fh)_1\otimes B$ the diamond product is the product of $U(\Fgl_n)$, so $y\equiv\Tr(E^N)$, and therefore $y=\Tr(E^N)$. Since $\tau(L)=K$ and $\tau$ is the identity on $U'(\Fh)$, the second identity follows. The elements $\Tr(E^N)$, $1\le N\le n$, are free generators of $\CZ(\Fgl_n)$, so the last statement follows from Theorem \ref{thm:center}.
\end{proof}

\begin{Remark}\label{rem:KO}
Khoroshkin and Ogievetsky work with a smaller algebra than $\DR(\Fgl_n)$, the subalgebra in which the only elements of $U(\Fh)$ that are inverted are products of the factors $e_{ii}-e_{jj}+k$ above. They conjectured in \cite[Section 4.2]{KhoOgi2017} that its center is freely generated by $\Tr(L^NQ^-)$ and $\Tr(K^NQ^-)$, $N=1,\ldots,n$. This follows too. Indeed, a central element $z$ of the subalgebra commutes with $U(\Fh)$, hence with $U'(\Fh)$, and with $B$, so it is central in $\DR(\Fgl_n)$. As in the proof above the denominator $d$ is constant, so $z$ is in the image of $\CZ(\Fgl_n)\otimes\CZ(\Fgl_n)$, which is freely generated by these elements.
\end{Remark}

So the central elements $\Tr(L^NQ^-)$ are determined by their values at infinity, which are the Gelfand invariants. For example, for $n=2$ and $N=1$, with $\mathring h=h_1-h_2+1$ in the notation of \cite{KhoOgi2017},
\begin{equation}
\Tr(LQ^-)=\Bigl(s_{11}-\frac{1}{\mathring h}s_{22}\Bigr)+\frac{\mathring h+1}{\mathring h}s_{22}=s_{11}+s_{22}.
\end{equation}

\subsection{The ghost center of $\DR(\Fosp(1|2n))$}
Let $\Fg=\Fosp(1|2n)$. Then $\CA(\Fg)=\CZ(\Fg)\,Q$ for an even element $Q$, the Scasimir, for which $\ga(Q)$ is proportional to $\prod_{i=1}^n(\la+\rho,\varepsilon_i)$, where $\pm\varepsilon_i$ are the odd roots, see \cite[Corollary 4.2.4 and Section 4.3.2]{Gor2000} and \cite{ArnBauFra1997}. So Theorem \ref{thm:center} gives:

\begin{Corollary}\label{cor:ghost}
The ghost center of $\DR(\Fosp(1|2n))$ is the image of $\CZ(\Fg)\otimes\CZ(\Fg)+(\CZ(\Fg)\otimes\CZ(\Fg))(Q\otimes Q)$.
\end{Corollary}

For $n=1$ this is the description of the ghost center in \cite{HarWil2023}. The parameters $x$ and $y$ used there are the sum and the difference of the shifted highest weights $\la+\rho$ and $\mu+\rho$, in suitable coordinates, so that $Q\otimes Q$ corresponds to $x^2-y^2$. Neither $Q\otimes1$ nor $1\otimes Q$ gives an element of the ghost center, since each is odd under $W$ in only one of the two variables.

\end{document}